\documentclass[11pt,letterpaper]{article}
\usepackage[margin=1.16in]{geometry}
\usepackage[T1]{fontenc}
\usepackage{lmodern}
\usepackage{amsmath,amssymb,amsthm}
\usepackage{microtype}
\usepackage[hidelinks,pdfauthor={Sasha Lempers},pdftitle={Border determinantal complexity of disjoint products and matching cubics}]{hyperref}
\newtheorem{theorem}{Theorem}[section]
\newtheorem{lemma}[theorem]{Lemma}
\newtheorem{proposition}[theorem]{Proposition}
\newcommand{\bdc}{\underline{\mathrm{dc}}}
\newcommand{\dc}{\mathrm{dc}}
\newcommand{\per}{\operatorname{per}}
\newcommand{\Frac}{\operatorname{Frac}}
\newcommand{\Span}{\operatorname{span}}
\newcommand{\Res}{\operatorname{Res}}
\newcommand{\Div}{\operatorname{div}}
\newcommand{\CC}{\mathbb C}
\newcommand{\ZZ}{\mathbb Z}
\newcommand{\one}{\mathbf{1}}
\newcommand{\ee}{\mathbf{e}}
\newtheorem{corollary}[theorem]{Corollary}
\title{Border determinantal complexity of\\ disjoint products and matching cubics}
\author{Sasha Lempers\\[-1pt]\small Independent researcher, France}
\date{}
\begin{document}
\maketitle
\begin{abstract}
Let \(r\ge3\) and \(d\ge2\). Over an algebraically closed field of characteristic zero, we prove that the sum of \(r\) products of \(d\) variables has border determinantal complexity \(r(d-1)+1\) when all \(rd\) variables are distinct. This gives the sharp maximum at border Chow rank at most \(r\) in at least \(rd\) variables. We also determine the border determinantal complexity of all weighted three-by-three matching cubics. This gives a new proof that the three-by-three permanent has border determinantal complexity seven. Both lower bounds allow arbitrary affine pencils with poles in the approximating parameter. On an irreducible limiting hypersurface, translations along kernel fibres yield a frame of tangent directions preserving the residue form. A diagonal degeneration of this frame converts exponent relations into a count of required coordinate pivots. This count settles the disjoint products. For the permanent we use the remaining differential identities, obtaining either a two-dimensional divergence obstruction or a maximal-minor identity on a four-dimensional space. The main results are formalized in Lean.
\end{abstract}

\section{The coefficient-space problem}\label{sec:intro}
Let \(k\) be algebraically closed of characteristic zero. Let \(X\) be a list of \(N\) independent variables. Write \(D_m\) for the image of the polynomial map
\[
 (A_0,\ldots,A_N)\longmapsto
 \det\left(A_0+\sum_{j=1}^N X_j A_j\right),
 \qquad A_j\in\operatorname{Mat}_m(k).
\]
We take its Zariski closure in \(k[X]_{\le m}\), with \emph{all} coefficients including the constant. Write \(\dc(f)\), respectively \(\bdc(f)\), for the least positive \(m\) with \(f\in D_m\), respectively \(f\in\overline{D_m}\). Adjoining an identity block gives monotonicity for both conditions under the closed linear inclusions of coefficient spaces. Invertible linear changes of variables preserve both conditions by composition and its inverse.

A fixed linear substitution, including an identification of variables, induces a linear map on coefficient spaces and takes every pencil to a pencil of the same size. It therefore takes the closure into the corresponding closure. This observation will connect our two examples.

\begin{theorem}\label{th:products}
Let \(r\ge 3\) and \(d\ge 2\). In \(rd\) independent variables put
\[
 F_{r,d}=\sum_{i=1}^r\prod_{j=1}^d X_{ij}.
\]
Then \(\bdc(F_{r,d})=\dc(F_{r,d})=r(d-1)+1\).
\end{theorem}

Here all coefficients of the row products are one. We next allow the products to intersect and vary the coefficients independently. Arrange nine independent variables in a physical matrix \(X\) and in an incidence grid \(Y\).
\[
 X=\begin{pmatrix}a&b&c\\d&e&f\\g&h&i\end{pmatrix},\qquad
 Y=\begin{pmatrix}e&i&a\\g&b&f\\c&d&h\end{pmatrix}.
\]
The rows and columns of \(Y\) encode respectively the even and odd perfect matchings of \(X\). For \(\alpha=(A,B,C)\), \(\beta=(D,E,F)\) put
\[
 \begin{aligned}
 H_{\alpha,\beta}&=\sum_{u=1}^3\alpha_u\prod_{v=1}^3Y_{uv}
                  +\sum_{v=1}^3\beta_v\prod_{u=1}^3Y_{uv}\\
   &=Aaei+Bbfg+Ccdh+Dceg+Ebdi+Fafh,\qquad U=ABC,\quad V=DEF.
 \end{aligned}
\]
\begin{theorem}\label{th:family}
For all \(\alpha,\beta\in k^3\),
\[
 \bdc(H_{\alpha,\beta})=\dc(H_{\alpha,\beta})=
 \begin{cases}
 1 & \alpha=\beta=0,\\
 3 & (\alpha,\beta)\ne(0,0),\quad U+V=0,\\
 7 & U+V\ne0.
 \end{cases}
\]
\end{theorem}

When all coefficients are nonzero, the only parameter we will need is \(q=V/U\). Our normal form is
\[
 G_q=aei+bfg+cdh+ceg+bdi+qafh .
\]
The missing-term case \(G_0\) will be covered by Theorem~\ref{th:products}. At \(q=1\) we obtain the following answer to the order-three question in the arXiv v3 text of \cite[Problem 2.4, p.~4]{Landsberg}.

\begin{corollary}\label{th:main}
For \(P=\per_3(X)=\sum_{\sigma\in S_3}\prod_{j=1}^3 X_{j,\sigma(j)}\) we have \(\bdc(P)=\dc(P)=7\).
In the \(5005=\binom{15}{6}\) coordinates indexed by monomials of total degree at most six, its coefficient vector lies outside the common zero set of the polynomial equations of the size-six image.
\end{corollary}

\subsection*{Earlier bounds and conventions}
For the disjoint products over \(\CC\), Ju \cite[Theorem 1.5 and Proposition 4.7]{Ju} determined the exact values for \(d=2,3,4\) and gave the border lower bound \(\lceil rd/2\rceil\). Xu \cite[Theorem 1.3]{Xu} settled the exact question \cite[Question 1.7]{Ju} in all degrees over arbitrary fields. Theorem~\ref{th:products} answers the border question of \cite[\S6, p.~20]{Xu} for \(r\ge3,\ d\ge5\) and gives the same formula in degrees two through four. The sharp result about border Chow rank in Section~\ref{sec:products} is the counterpart for closures of Xu's exact Corollary~1.4.
For a homogeneous form \(F\) of degree \(d\) and \(m\ge d\), homogenization in a new variable \(t\) is a linear isomorphism from \(k[X]_{\le m}\) to degree-\(m\) forms in \(t,X\). It sends \(F\) to \(t^{m-d}F\) and the pencil to \(tA_0+\sum X_jA_j\) inside the determinant. The inverse sets \(t=1\). Thus either formulation gives exactly the same closure. To compare with the determinant orbit, embed the variables in \(m^2\) coordinates when there is room. An arbitrary linear substitution is a limit of invertible ones. Conversely, projection back to the specified variables sends the orbit into the image of linear substitutions and preserves the padded target. The image is a cone by rescaling one row, so passing to its projectivization gives the same test at a nonzero target. This proves the equivalence for the size-six question. See also \cite[Lemma 2.2]{Ju} for concise homogeneous forms.

Over \(\CC\), Landsberg, Manivel and Ressayre \cite[Theorem 1.1.1]{LMR} give the lower bound \(n^2/2\) for the border determinantal complexity of \(\per_n\), hence at least five here. Alper, Bogart and Velasco \cite[Corollary 1.4]{ABV} obtained exact complexity seven. The exact weighted classification over \(\CC\) is already in \cite[Proposition 5.2]{Matching}. We must exclude membership in the closure at the preceding size. The coefficient \(q\) in that paper is moved to our position by cyclically relabelling columns. In \cite[Theorem 1.1]{OpenAI}, 1408 is a sufficient threshold. The bound in \cite[Theorem 1.3]{Ju} is stated for orders at least four. The multipliers in \cite[\S5.3, (5.5)]{Xu} involve the matrix entries. They cannot simply serve as powers of the independent homogenizing variable. Indeed the span of the first derivatives of a polynomial in nine variables has dimension at most nine, also after linear substitutions into more variables and limits, by the minor equations. For \(t^j P\), \(j>0\), the nine physical derivatives are independent by their disjoint monomial supports, and the \(t\)-derivative has different \(t\)-degree. This comparison concerns substitutions of those products only.

\subsection*{Strategy}
The two families share a difficulty. Degenerating a pencil may destroy the kernel map that exhibits affine spaces on its determinant hypersurface. We keep the translations along these spaces, expressed in physical coordinates. Section~\ref{sec:frame} shows that after a suitable choice of basis the velocity matrix survives with full rank and preserves a preferred volume, the residue of the hypersurface. Ju \cite[Theorem 1.2]{Ju} uses kernel incidence and Grassmannian limits to obtain affine subspaces through points. We need simultaneous differential constraints on a rational family of directions.

In Section~\ref{sec:weights} we adapt the frame to the diagonal symmetries of the polynomial. The dimension of the space of exponent differences then controls how many disjoint sets of variables must carry independent rescalings. The residue forces each set to contain a precise number of pivots. In Section~\ref{sec:products} two such sets already require too many pivots. This settles the lower bound for disjoint products and, by specialization, the nontrivial incomplete supports of Theorem~\ref{th:family}.

With six terms the count alone gives no set. We retain the same frame and distinguish whether a nonzero balanced rescaling is present. In the split case two directions live in one row or column of the physical matrix. The remaining direction reduces to a straight motion preserving a specific two-variable density. In the transverse case the three directions complement five torus directions. The volume of this basis propagates from the generic point to a polynomial identity on the entire plane. Its behaviour at missing entries is the key to the final classification.
\section{A frame on the limiting hypersurface}\label{sec:frame}

Write \(f_j=\partial f/\partial X_j\). For a nonconstant irreducible \(f\), let
\(K=\Frac(k[X]/(f))\), with \(x_j\) the images of the coordinates. Choose \(o\) such that \(f_o\ne0\). Its image in \(K\) is nonzero by degree. The \(x_i\) for \(i\ne o\) are algebraically independent, and \(x_o\) is separable algebraic over their field. Write \(D_i\) for the commuting coordinate derivatives for \(i\ne o\). Fix an order and a sign for the residue form
\[
 \Omega=\Res_{f=0}\frac{\bigwedge_i dX_i}{f}
        =\pm \rho\bigwedge_{i\ne o}dx_i,\qquad \rho=1/f_o(x).
\]
Only its constant multiple matters. Its expressions in different charts agree up to sign by \(df=0\) on the hypersurface. For a derivation \(V\) write
\[
 \Div_\Omega V=\rho^{-1}\sum_{i\ne o}D_i(\rho Vx_i).
\]
This is the coefficient of the Lie derivative of the form. In particular
\(\Div_\Omega(aV)=a\Div_\Omega V+V(a)\).

\begin{lemma}[Lifting the parameters]\label{lem:arc}
A point in the closure of the image of a polynomial map between affine spaces over \(k\) is the reduction of its value on a tuple in \(k((s))\) whose image is integral over \(k[[s]]\) in the sense that all output coordinates belong to \(k[[s]]\). The converse holds.
\end{lemma}
\begin{proof}
For the forward implication compactify the source by projective space and close the graph in its product with the affine target. The projection is proper and contains the given point in its image. Choose a closed point above it. If this point is on the original graph a constant tuple works. Otherwise choose an integral curve through it meeting the original graph.

Here is a justification of the curve choice. In an affine neighbourhood in the irreducible graph closure of dimension \(d\), the complement of the original graph has dimension at most \(d-1\). For \(d>1\) cut by a hyperplane through the point containing neither the variety nor any positive-dimensional component of the complement. The finitely many forbidden conditions are proper over the infinite field. Each component of the section through the point has dimension \(d-1\) by the principal ideal theorem and the dimension formula, whereas its intersection with the complement has dimension at most \(d-2\). Repeat on one such component with reduced structure. For \(d=1\) take the curve itself.

Normalize the curve and complete at a point over the chosen one. The residue field is \(k\), so expansion in a uniformizer identifies the completed local ring with \(k[[s]]\). The affine source parameters are rational functions on the curve, hence Laurent series, and the target coordinates are regular with the prescribed values. Conversely, an equation of the image is a polynomial identity in the source coordinates, since \(k\) is infinite. Substitute the Laurent tuple and reduce the output identity. This proves the assertion. See \cite{LL} for curve selection and compare \cite[Theorem 31]{DL} for a quantitative statement over \(\CC\).
\end{proof}

\begin{proposition}[Residue frame]\label{prop:frame}
Suppose \(2\le m<N\), \(f\) is irreducible and \(f\in\overline{D_m}\). Set \(p=N-m\). There are \(p\) derivations \(V_j\) of \(K\), indexed by a set \(P_0\) of \(p\) coordinate positions, such that the \(N\) by \(p\) matrix \(B_{ij}=V_jx_i\) satisfies
\begin{equation}\label{eq:frame}
 B_{P_0}=I_p,\qquad V_j B_{i\ell}=0,\qquad \Div_\Omega V_j=0.
\end{equation}
In particular the derivations commute.
\end{proposition}

\begin{proof}
Put \(O=k[[s]]\), \(E=k((s))\). By Lemma~\ref{lem:arc} take a pencil \(M_*\) over \(E\) such that \(\det M_*\in O[X]\) reduces to \(f\). Order the variables as \(x_1,\ldots,x_m,y_1,\ldots,y_p\), where \(x_1\) denotes the coordinate chosen as \(o\). We use the same letters for indeterminates and their restrictions. Write \(y=y_1\) for the next construction.

\smallskip
\noindent\emph{Simultaneous genericity.}
Choose \(a\ge0\) with \(s^a M_*\) integral and put
\[
 H=[\,x\mid x_1\ee_2-y\ee_1\mid\cdots\mid x_1\ee_m-y\ee_{m-1}\,],
 \qquad M=M_*+\beta s^{(m-1)a+1}H .
\]
Here \(x=(x_1,\ldots,x_m)^t\) and \(\ee_j\) are coordinate vectors. Each changed determinant term has order at least one, even allowing \(m-1\) poles of order \(a\). Thus \(F=\det M\) has the same reduction for every \(\beta\in k\).

Write \(M=[b\mid C]=A+\sum X_i L_i\), \(u=(1,-z)^t\) for a column of length \(m\), and put
\[
 T(z)=[L_{x_1}u\mid\cdots\mid L_{x_m}u],\qquad
 \delta=\det C_{\{2,\ldots,m\}}.
\]
We may arrange that \(F\) has degree \(m\) and is absolutely irreducible over \(E\), and that \(Mu=0\) has a point at which \(\det T\) and \(\delta\) are both nonzero. Indeed,
\[
 \det H=x_1^m+\sum_{j=2}^m y^{j-1}x_1^{m-j}x_j
\]
is primitive linear in \(x_m\) over every field extension, since the term independent of \(x_m\) is prime to \(y^{m-1}\). For \(H\) the columns of \(T\) are \(\ee_1-\sum_{j=2}^m z_{j-1}\ee_j\) and \(\ee_2,\ldots,\ee_m\), so \(T\) is lower unitriangular and \(\det T=1\). At \(y=1\), all other \(y_j=0\) and \(z=(-1,\ldots,-1)^t\), the solution is \(x=\ee_1-\ee_m\) and \(\delta=1\).

On the line of pencils \(H+\tau M_*\) these conditions hold on an open neighbourhood of zero. For irreducibility, homogenize in degree \(m\) after imposing full degree. Reducible forms are a finite union of closed images of products of projective spaces under multiplication. For the other conditions, fix the displayed values of \(y_j,z\), invert \(T\), and test \(\delta\) at the rational solution for \(x\). Only finitely many \(\tau\) are excluded. Scaling by a nonzero scalar preserves the tests. Taking \(\tau=(\beta s^{(m-1)a+1})^{-1}\) gives some admissible \(\beta\ne0\) in the infinite field \(k\).

\smallskip
\noindent\emph{Two eliminations.}
On the chart \(\det T\ne0\), the equations \(Mu=0\) give
\[
 x=-T^{-1}\left(Au+\sum_{j=1}^p y_j L_{y_j}u\right).
\]
Conversely on \(F=0,\ \delta\ne0\), the last \(m-1\) equations give \(z\), and the first follows by elimination. The rank there is \(m-1\). These inverse formulas on nonempty opens identify the function field \(K_E\) of \(F=0\) with \(E(y_1,\ldots,y_p,z_1,\ldots,z_{m-1})\). Irreducibility ensures density. Other components of the incidence variety play no role.

Let \(J=\det(\partial(x_2,\ldots,x_m)/\partial z)\) at fixed \(y_j\). Replacing the first column by \(Mu\) leaves the determinant unchanged. Differentiate with respect to \(x_1\) at fixed \(z\) before restricting to the incidence variety. There the first column is zero. Differentiation of the incidence equations in \(z\) gives \(T\partial_z x=C\). Consequently
\[
 F_{x_1}=\det[L_{x_1}u\mid C]=\det T\cdot J .
\]
The left side is nonzero in \(K_E\), by degree and its nonzero special derivative. In coordinates \((y_1,\ldots,y_p,z)\) the residue has coefficient \(\pm J/F_{x_1}=\pm1/\det T(z)\). Thus the derivatives in the \(y_j\) at fixed \(z\) have divergence zero. Their velocities have an identity block and they annihilate all velocities since \(x\) is affine in the \(y_j\).

\smallskip
\noindent\emph{Specialization.}
The primitive polynomial \(F\) gives a domain \(O[X]/(F)\) inside \(K_E\), by Gauss's lemma. Localizing at the prime \((s)\) gives a discrete valuation ring \(R\) with fraction field \(K_E\) and residue field \(K\). Indeed its maximal ideal is nonzero and principal and its reduction is the fraction field of \(k[X]/(f)\). The horizontal operation of restricting rational functions to \(F=0\) is defined on \(E[X]_{(F)}\). The subsequent vertical reduction is defined only when the restriction belongs to \(R\).

The element \(F_{x_1}\) is a unit in \(R\). The derivations
\[
 \partial_{X_i}-(F_i/F_{x_1})\partial_{x_1},\qquad X_i\ne x_1,
\]
computed on representatives, kill \(F,s\), preserve the local ring and induce the corresponding \(D_i\) after reduction. These statements follow from the quotient rule and the unit denominator. They commute, since their brackets kill the free coordinates and the remaining coordinate is separable over the field they generate.

Among the nonzero maximal minors of the velocity matrix choose one of least valuation. Multiply on the right by the inverse of this square submatrix. Cramer's rule gives entries in \(R\) and an identity block. The old fields annihilate the change of basis, so the new fields still annihilate all new entries and have zero divergence. In the free physical coordinates these are identities in \(R\), using the unit density \(1/F_{x_1}\). Reduction proves \eqref{eq:frame}. The bracket kills every coordinate, hence vanishes. We have specialized the normalized velocities without specializing \(z,T^{-1}\), or the original kernel line.
\end{proof}

\section{A diagonal degeneration of the frame}\label{sec:weights}

Let \(f=\sum_{\alpha\in S}c_\alpha X^\alpha\) be homogeneous irreducible of degree at least two, with its exact support \(S\). Each \(x_i\) is nonzero in \(K\). Set
\[
 E_0=\Span_{\mathbb Q}\{\alpha-\alpha_0:\alpha\in S\},\qquad
 h=\dim E_0,\qquad \Lambda=E_0\cap\ZZ^N ,
\]
for any fixed \(\alpha_0\in S\). A vector \(e\in K^N\) is \emph{balanced} if the numbers \(\alpha\cdot e\) are all equal. For a frame with pivot set \(P_0\) write
\[
 U_{ij}=x_j B_{ij}/x_i,\quad j\in P_0,\qquad
 W=\operatorname{im} U=\operatorname{diag}(x)^{-1}\operatorname{im}B .
\]
We use logarithmic velocities only as ratios in \(K\).

\begin{lemma}\label{lem:torus}
We may choose the frame in Proposition~\ref{prop:frame} such that all \(U_{ij}\) belong to \(L=k(x^\lambda:\lambda\in\Lambda)\). For this choice, every balanced \(e\) and the derivation \(R_e\) with \(R_e x_i=e_i x_i\) satisfy
\begin{equation}\label{eq:weight}
 R_e B_{ij}=(e_i-e_j)B_{ij}.
\end{equation}
\end{lemma}

\begin{proof}
Start with any frame. Give all maximal minors of \(U\) a common polynomial denominator, nonzero in \(K\). Group their polynomial numerators by classes modulo \(\Lambda\). For each class \(\gamma\) use a single representative \(a_\gamma\) across the whole tuple. The contributions take the form \(x^{a_\gamma} c_{I\gamma}\), \(c_{I\gamma}\in L\), where \(I\) indexes a minor. Discard classes whose coefficient vector vanishes in \(K\). A pivot minor is one, so at least one class remains.

Choose \(n\in\ZZ^N\cap E_0^\perp\) separating the finitely many remaining classes by \(n\cdot a_\gamma\). Indeed each forbidden equality cuts out a proper rational hyperplane in \(E_0^\perp\). This is why the saturated lattice is used. Set \(g_i=\epsilon^{n_i}\). The substitution \(\tau x_i=g_i x_i\) defines an automorphism of \(K(\epsilon)\) fixing \(\epsilon\), since it scales \(f\) by \(\chi=\epsilon^{n\cdot\alpha_0}\), and its inverse uses \(-n\). It fixes \(L\). All differentials here are relative to \(k(\epsilon)\), so the extended derivations fix \(\epsilon\). The transformed velocities and fields are
\[
 \widetilde B_{ij}=g_i^{-1}g_j\tau(B_{ij}),\qquad
 \widetilde V_j=g_j\tau V_j\tau^{-1}.
\]
They satisfy the frame identities. In fact the residue changes by the scalar \(\prod_i g_i/\chi\), since \(g_o\tau(f_o)=\chi f_o\). This scalar is constant for the derivations. Also \(\widetilde U=\tau U\).

In the unique class of least weight select a nonzero coefficient with index \(I\). Every maximal minor divided by the \(I\)-minor is regular at \(\epsilon=0\) and reduces to the ratio of the corresponding coefficients in that class. The same pivot minimizes order for the physical minors since the factors \(x_i\) are units. Normalize \(\widetilde B\) on \(I\) as in Proposition~\ref{prop:frame}. The corresponding logarithmic matrix is \(\widetilde U(\widetilde U_I)^{-1}\), since the diagonal factors for the old pivots cancel. The derivations \(D_i\) preserve \(K[\epsilon]_{(\epsilon)}\) and commute with reduction. Thus \eqref{eq:frame} survives. Cramer's rule for the logarithmic matrix shows that its new entries are exactly the reduced ratios of minors, using ordered row replacements. Rename \(I\) as \(P_0\).

For balanced \(e\in K^N\), the \(k\)-derivation \(k[X]\to K\) given by \(h\mapsto\sum_i e_i x_i(\partial_i h)(x)\) kills \(f\), since the sum for \(f\) is the common weight times \(f(x)\). It descends to \(k[X]/(f)\) and extends uniquely to \(R_e\) on \(K\) by the quotient rule. Even for nonconstant \(e_i\), only the monomials are differentiated in this calculation and in \(R_e(x^\lambda)=(\lambda\cdot e)x^\lambda\). Thus \(R_e\) kills \(L\). Differentiating \(x_i U_{ij}=x_j B_{ij}\) proves \eqref{eq:weight}. The procedure only degenerates a rational frame on \(f=0\). No equivariance of a pencil or of its limiting process is assumed.
\end{proof}

\begin{lemma}[Count of pivots]\label{lem:count}
Use the frame selected in Lemma~\ref{lem:torus}, with \eqref{eq:frame} and \eqref{eq:weight}. If a balanced \(e\) belongs to \(W\), then \(B_{ij}\ne0\) implies \(e_i=e_j\). Each nonzero level of \(e\) has indicator in \(W\). Every indicator \(\one_A\in W\) is balanced of some weight \(b\) and satisfies
\[
 |P_0\cap A|=|A|-b .
\]
There are at least \(p-h+1\) disjoint nonempty such sets whenever this number is positive.
\end{lemma}
\begin{proof}
For \(e\in W\) we have \(R_e=\sum_{j\in P_0}e_j x_j V_j\) whenever \(R_e\) is defined. It kills \(B\). For balanced \(e\), \eqref{eq:weight} gives the support restriction. Since \(U\) has an identity block, in \(e=\sum e_j U_j\) retaining pivots at a given nonzero level and dividing by that value produces its indicator.

Any indicator in \(W\) gives a tangent velocity. Thus \(f\) divides \(\sum_\alpha (\sum_{i\in A}\alpha_i)c_\alpha X^\alpha\), which has degree at most \(\deg f\). Comparing coefficients proves balance. This Euler field has divergence \(|A|-b\) for \(\Omega\), by the weight of the residue computed above, or directly since \(R_{\one_A}(\rho)=(\one_A(o)-b)\rho\). In the frame the same divergence is \(\sum_{j\in P_0\cap A} V_jx_j\). A nonempty set has at least one such pivot.

Finally the vector
\[
 (x_i f_i)_i=\sum_\alpha c_\alpha x^\alpha(\alpha-\alpha_0)
\]
is nonzero in \(E_0\otimes K\) and annihilates \(W\). The restrictions of the forms from \(E_0\) to \(W\) therefore have rank at most \(h-1\). The balanced subspace in \(W\) has dimension at least \(p-h+1\). Take a basis normalized to an identity minor, then a linear combination whose coordinates at those pivot positions are distinct and nonzero. Its corresponding level sets suffice.
\end{proof}

\section{Disjoint products}\label{sec:products}

The support of \(F_{r,d}\) consists of \(r\) disjoint rows. This makes both
the dimension of the space of exponent differences and the minimum number
of pivots required by a nonempty balanced set independent of the row length.

\begin{proof}[Proof of Theorem~\ref{th:products}]
Write \(F_{r,d}=AX_{11}+B\), where \(A=\prod_{j=2}^d X_{1j}\) and
\(B\) is the sum over the other rows. The nonzero polynomial \(B\)
involves no first-row variable, so \(\gcd(A,B)=1\). The polynomial is
primitive and linear in \(X_{11}\), hence irreducible. It is homogeneous
of degree \(d\). Its exponent vectors \(\alpha_i\) are the row indicators.
They are linearly independent over \(\mathbb Q\), as one sees by reading
a single column. Thus the \(\alpha_i-\alpha_1\) for \(2\le i\le r\)
form a basis of \(E_0\), giving \(h=r-1\).

Suppose \(F_{r,d}\in\overline{D_m}\) with \(m=r(d-1)\).
There are \(rd-m=r\) pivots. Lemmas~\ref{lem:torus}
and~\ref{lem:count} give at least \(r-h+1=2\) disjoint nonempty
balanced sets for the same pivot set \(P_0\). Each such set \(S'\)
meets every row in the same number \(b\) of cells. Since the rows
partition the variables, \(b\ge1\) and
\[
 |S'|=rb,\qquad |S'\cap P_0|=(r-1)b\ge r-1.
\]
Two disjoint sets therefore require at least \(2(r-1)>r\) pivots.
This excludes size \(m\) and, by monotonicity, all smaller sizes.

For the upper bound we give the path matrix of
\cite[Lemma 3.1, (3.1)]{Xu}, with the signs of its root row and
root column reversed. Index the rows and columns by a root \(0\) and
the vertices \((i,j)\) with \(1\le i\le r\), \(1\le j\le d-1\).
The only nonzero entries are
\[
 \begin{aligned}
 M_{0,(i,1)}&=X_{i1},&
 M_{(i,j),(i,j)}&=1,\\
 M_{(i,d-1),0}&=-X_{id},&
 M_{(i,j),(i,j+1)}&=-X_{i,j+1}\quad(1\le j<d-1).
 \end{aligned}
\]
The last type of entry is absent when \(d=2\). Add to column \(0\)
each column \((i,j)\) multiplied by \(\prod_{t=j+1}^d X_{it}\).
In row \((i,j)\) this product cancels the contribution from the next
vertex on the path, which is the root when \(j=d-1\).
The resulting column has \(F_{r,d}\) at the root and zeros elsewhere.
Deleting the root row and column leaves an upper unitriangular matrix
when vertices are ordered by increasing \(j\). Hence
\(\det M=F_{r,d}\), as required.
\end{proof}

The strict inequality in the pivot count explains the restriction
\(r\ge3\). For two rows and \(d\ge2\) place \(X_{1j}\) on the diagonal
of a \(d\) by \(d\) matrix, \(X_{2j}\) in position \((j,j+1)\) for
\(j<d\), and \((-1)^{d-1}X_{2d}\) in position \((d,1)\), with all other
entries zero \cite[Lemma 3.1]{Xu}. Only the identity and the full cycle
contribute, giving \(F_{2,d}\). Degree forces both minima to equal \(d\).
For \(d=1\) the single entry \(F_{r,1}\) suffices.

\subsection*{The sharp border Chow bound}
A form of degree \(d\) has border Chow rank at most \(r\) if it belongs to the Zariski closure of the sums of \(r\) products of \(d\) homogeneous linear forms, allowing zero summands. Denote this closed set in \(n\) variables by \(\mathcal C_{r,d}(n)\).

\begin{corollary}\label{cor:chow}
If \(r\ge3,\ d\ge2,\ n\ge rd\), then
\[
 \max_{f\in\mathcal C_{r,d}(n)}\bdc(f)=r(d-1)+1 .
\]
\end{corollary}
\begin{proof}
Every sum before taking the closure is a linear substitution in \(F_{r,d}\). Applying this substitution to the path matrix gives size \(r(d-1)+1\). Its closed border locus therefore contains \(\mathcal C_{r,d}(n)\). Conversely place \(F_{r,d}\) in \(rd\) of the \(n\) variables. A substitution fixing them and mapping the others to one of them would carry any smaller border representation back to the original space, contrary to Theorem~\ref{th:products}.
\end{proof}

Even fixing the rank need not give equality for an individual form. For instance \(z\sum_{j=1}^3u_jv_j\), in nine variables with two unused, has border Chow rank three. Its first derivatives span a space of dimension seven, whereas two products of three linear forms give dimension at most six, a closed minor condition. A block diagonal sum of \([z]\) and the size-four path matrix for \(F_{3,2}\) gives exact size at most five.
\section{The two parities of matchings}\label{sec:reduction}

Theorem~\ref{th:family} concerns six independently weighted monomials. We first settle the upper bounds and show why Theorem~\ref{th:products} handles every incomplete support where a lower bound beyond degree is needed.

\begin{proposition}\label{prop:grid}
Every \(H_{\alpha,\beta}\) admits a size-seven pencil. If \(U+V=0\) it admits a size-three pencil. If \(U+V\ne0\) and \(UV=0\), then \(H_{\alpha,\beta}\notin\overline{D_6}\). For \(UV\ne0\) an invertible diagonal substitution takes \(G_{V/U}\) to \(H_{\alpha,\beta}\).
\end{proposition}
\begin{proof}
For the upper bound put
\[
 T=\begin{pmatrix}Ae&0&Ff\\Ed&Bf&0\\0&De&Cd\end{pmatrix},
 \qquad
 M_7=\begin{pmatrix}
 0&(a,b,c)&0\\
 0&I_3&-T\\
 -(i,g,h)^t&0&I_3
 \end{pmatrix}.
\]
The bottom right block has determinant one. Its Schur complement gives
\(\det M_7=(a,b,c)T(i,g,h)^t=H_{\alpha,\beta}\). This is a weighted version of Grenet's construction \cite{Grenet}. The form \(G_{-1}\) is the determinant with rows \((a,b,-c),(-d,e,f),(g,h,i)\).

\smallskip
\noindent\emph{Both parities incomplete.}
Suppose \(U=V=0\). Choose \(z,w\) with \(\alpha_z=\beta_w=0\).
In \(G_{-1}\), whose column coefficients in \(Y\) are \(\sigma=(1,1,-1)\), multiply \(Y_{uw}\) by \(\alpha_u\) for each \(u\) and \(Y_{zv}\) by \(\sigma_v\beta_v\) for each \(v\). The intersection is zero. Each product avoiding it acquires exactly its prescribed coefficient and the two products through it vanish. This substitution in the three by three determinant realizes \(H_{\alpha,\beta}\).

\smallskip
\noindent\emph{Exactly one parity complete.}
Transposing \(Y\) exchanges the two parities by a permutation of the variables. We can therefore take \(U\ne0,\ V=0\). Choose \(w\) with \(\beta_w=0\). In one row of \(Y\), multiply the cell in column \(w\) by \(s^{-2}\) and both other cells by \(s\), for \(s\ne0\). The row products are unchanged. Every active column term acquires a factor \(s\), and the term in column \(w\) remains zero. Equivalently one can use exponent \(+1\) only on the \(b\) active columns and \(-b\) on the chosen inactive one. Now scale \(Y_{uw}\) by \(\alpha_u^{-1}\) for each \(u\). The resulting polynomial is
\[
 F_{3,3}(Y)+s\sum_v\beta_v\prod_u Y_{uv}.
\]
If \(H_{\alpha,\beta}\in\overline{D_6}\), this line lies in the closed set for every \(s\ne0\) and hence also at \(s=0\), contradicting Theorem~\ref{th:products}. This includes \(G_0\) and the case of no active column.

\smallskip
\noindent\emph{Both parities complete.}
Multiply the cells of \(Y\) entrywise by
\[
 S=\begin{pmatrix}D&E&A/(DE)\\1&1&B\\1&1&C\end{pmatrix}.
\]
Its row products are \(A,B,C\), and its column products are \(D,E,U/(DE)\). Hence this invertible substitution sends \(G_{V/U}\) to \(H_{\alpha,\beta}\). When \(U+V=0\) this also supplies the required size-three determinant.
\end{proof}

Degree gives the lower bound three for any nonzero matching cubic, since the six monomials are distinct. The zero form is represented by \([0]\). For full support with \(U+V\ne0\) it remains to rule out size six for \(G_q\), \(q\ne0,-1\). A diagonal scaling acting with weight zero on each row product of \(Y\) cannot remove all three column products. Their weights sum to zero as well.

\subsection*{The alternative for full support}
From here on a \emph{stripe} is a row or column of \(X\), the physical matrix. Assume that \(q\ne0,-1\) and \(G_q\in\overline{D_6}\). The polynomial is primitive linear in \(a\), since \(ei+qfh\) is irreducible and cannot divide the coefficient \(fg+di\) of \(b\). Take the normalized frame of rank three. Its physical span does not contain \(x\), since the full indicator would give \(3=9-3\).

Balanced weights are the sums of row and column weights. Indeed the equalities for the first five monomials already give, writing a letter for its weight,
\[
 a=c+g-i,\quad b=c+h-i,\quad d=f+g-i,\quad e=f+h-i.
\]
The remaining five entries are free and the sixth monomial has the same weight. A basis consists of the all-ones vector and the first two row and first two column indicators. Thus \(h=4\), and counting alone gives no set.

If \(W\) contains a nonzero balanced weight, its nonzero level gives a nonempty indicator in \(W\). A binary matrix of row plus column weights consists of full rows or full columns. Indeed the difference between any two rows is constant, hence either all rows coincide or a pair consists of a full and an empty row, forcing every row to be constant. A union of \(b\) parallel stripes costs \(2b\) pivots. Thus a single stripe contains two pivots and the other pivot is outside. Lemma~\ref{lem:count} applied to this indicator separates their supports. We call this the \emph{split case}. In the \emph{transverse case}, \(W\) contains no nonzero balanced weight.

\section{The split case}\label{sec:split}

We first record the two-variable obstruction. The derivations may act on a much larger field.

\begin{lemma}\label{lem:plane}
Let \(U,W'\) be commuting derivations of a field of characteristic zero, with \(Uu=W'v=1\), \(Uv=W'u=0\). Put \(D=a'U+b'W'\). If
\[
 Da'=Db'=0,\qquad U(uv a')+W'(uv b')=0,
\]
then \(a'=b'=0\).
\end{lemma}
\begin{proof}
Suppose the velocity is nonzero. The Jacobian of \((a',b')\) in \(U,W'\) has this velocity in its kernel. Its determinant vanishes. Writing \(\delta=Ua'+W'b'\), applying \(U,W'\) to the two acceleration equations and adding gives \(D\delta=-\delta^2\), since the trace of the square of this Jacobian is \(\delta^2\). The volume equation is \(D(uv)=-uv\delta\). Differentiating gives \(2a'b'=2uv\delta^2\). Differentiating again gives \(3uv\delta^3=0\). Both coordinates are nonzero by duality. Thus \(\delta=0\), \(a'b'=0\) and \(a'v+ub'=0\), a contradiction.
\end{proof}

Permute rows and columns and transpose if necessary so that the isolated stripe is the first row. Throughout such relabellings put
\[
 G=Aaei+Bbfg+Ccdh+Dceg+Ebdi+Fafh,\qquad
 \Delta=ABC+DEF\ne0 .
\]
Here \(A,\ldots,F\) are nonzero constants, and \(B\) as a scalar is distinct from the frame matrix, whose individual columns we now denote by \(b_j\). The two parity products can interchange. Define \(X'=(d,e,f,g,h,i)\) and
\[
 Q(X')=\begin{pmatrix}Aei+Ffh\\ Bfg+Edi\\ Cdh+Deg\end{pmatrix}
 =\begin{pmatrix}0&Ff&Ae\\ Bf&0&Ed\\ De&Cd&0\end{pmatrix}
 \begin{pmatrix}g\\h\\i\end{pmatrix}.
\]
The displayed matrix has determinant \(\Delta def\). All three entries of \(Q\) are nonzero in the function field. In fact any binomial consisting of two distinct quadratic monomials with nonzero coefficients survives since it has degree less than three.

Let \(V\) be the frame field outside the stripe and \(w=V X'\). Then \(V(a,b,c)=0,\ Vw=0\). The vectors \(X',w\) are independent. Otherwise \(w\) is a nonzero multiple of \(X'\) by its pivot, and adding the dilation of the isolated stripe, which belongs to the physical span, recovers the forbidden radial vector. In particular the plane spanned by the full marker \(x\) and the velocity projects injectively to these six coordinates.

The other two columns span \(Q^\perp\) in the stripe by tangency and their pivots. Their entries are fixed by \(V\). Hence
\begin{equation}\label{eq:jets}
 VQ=sQ,\qquad V^2Q=2pQ,\qquad
 Q(w-TX')=(T^2-sT+p)Q(X')
\end{equation}
for \(s,p\in K\). The last identity follows by quadratic expansion. Thus the projective class of \(Q\) is constant on the plane wherever defined.

Eliminate \(a\), using \(Q_1\ne0\). The physical coordinates are now \(b,c,X'\). The six derivatives in \(X'\), denoted by \(\partial_j\), commute, and the zero divergence of \(V\) for the density \(1/Q_1\) says
\begin{equation}\label{eq:trace}
 V=\sum_{j=1}^6 w_j\partial_j,\qquad \sum_{j=1}^6\partial_j w_j=s .
\end{equation}
The choice of \(a\) is made after specialization. It is legitimate because the residue expressions differ only by the change of free coordinates and a constant sign.

\begin{lemma}\label{lem:roots}
Write the six ratios \(w_j/X'_j\) as a two by three array. Either each row is constant with distinct values on the two rows, or two different columns are constant with distinct values on these columns. The two values \(\alpha,\beta\) sum to \(s\).
\end{lemma}
\begin{proof}
Use the new coefficients
\((A',B',C',D',E',F')=(Aei,Bfg,Cdh,Deg,Edi,Ffh)\). For this proof suppress primes on these coefficients, write \(y\) for the array of ratios and define
\[
 N(y)=(Ay_e y_i+Fy_f y_h,\ By_f y_g+Ey_d y_i,\ Cy_d y_h+Dy_e y_g).
\]
Now \(ABC+DEF\) is the old \(\Delta\) times \(defghi\), and
\[
 AB-EF,\qquad AC-DF,\qquad BC-DE
\]
are nonzero. Each is a monomial times a nonzero quadratic binomial in the original coordinates. By \eqref{eq:jets}, for \(z=y-T\one\) we have \(N(z)=(T^2-sT+p)N(\one)\). Direct expansion gives
\begin{align*}
 (ABC+DEF)z_dz_ez_fz_g
 ={}&ACz_dz_eN_2(z)-ECz_d^2N_1(z)\\
 &+EFz_dz_fN_3(z).
\end{align*}
Thus the monic quadratic divides a product of linear factors and splits over \(K\).

At a root \(\alpha\), \(N(z)=0\) and some entry vanishes. If, for example, \(z_d=0\), then \(z_f z_g=z_e z_g=0\), so a row or a column is zero. The same argument works at every position. If a row of ratios has a common value \(\alpha\), the linear coefficients in the identity for \(N\) give an invertible linear system for the other row after subtracting \(s-\alpha\). Its determinant is up to sign \(ABC+DEF\). The two resulting values differ by nonradiality.

Suppose neither row is constant. A double root would mark a column, say \(y_d=y_g=\alpha=s/2\). Write \(x,y',z',w'\) for the four remaining differences from \(\alpha\) in positions \(e,f,h,i\). The constant and linear terms after shifting by the root give
\[
 Axw'+Fy'z'=0,\quad A(x+w')+F(y'+z')=0,\quad
 By'+Ew'=Cz'+Dx=0.
\]
Elimination gives \((ABC+DEF)xy'=0\). If \(x=0\) then \(z'=0\) and \(AB-EF\ne0\) kills \(y',w'\). If \(y'=0\) then \(w'=0\) and \(AC-DF\ne0\) kills \(x,z'\). Cyclic permutation accounts for the remaining minor. Hence the two roots are distinct and mark distinct columns.
\end{proof}

We now construct complementary fields. A six-vector denotes also the derivation with those components in the six free directions, keeping \(b,c\) fixed. We seek \(P_1,P_2\) satisfying
\begin{align}
 P_1+P_2&=X',& w&=\alpha P_1+\beta P_2,\label{eq:pair}\\
 P_j(P_\ell)&=\delta_{j\ell}P_\ell,&
 \sum_i\partial_i(P_j)_i&=3.\label{eq:project}
\end{align}
The derivative of a vector is taken componentwise. If the two rows have constant ratios, take \(P_1=(d,e,f,0,0,0)\), \(P_2=X'-P_1\), and \(u=d,v=g\). This is the case where the projection of the plane onto the first of the two remaining rows has rank one.

Otherwise place the constant columns first and second, of ratios \(\alpha,\beta\) respectively. Now that projection has rank two. Revert to the original constant coefficients of \(G\). Set \(u=d,v=e\) and \(P_1=(w-\beta X')/(\alpha-\beta)\). Thus
\[
 P_1=(d,0,\xi,g,0,\eta),\qquad P_2=X'-P_1 .
\]
The first two components of \(VQ=sQ\) give
\begin{equation}\label{eq:projector}
 S\binom{\xi}{\eta}=\binom{Q_1}{0},\qquad
 S=\begin{pmatrix}Fh&Ae\\Bg&Ed\end{pmatrix},\qquad
 S\binom{f}{i}=\binom{Q_1}{Q_2}.
\end{equation}
Again \(\det S\ne0\) by degree. The first row of \(S\) has weights \(0,1\) under \(P_1,P_2\), the second weights \(1,0\). Each \(P_j\) sends \(Q_1\) to \(Q_1\) by \eqref{eq:projector}. Differentiating its first equation gives \(P_1(\xi,\eta)=(\xi,\eta)\), \(P_2(\xi,\eta)=0\). This proves the action in \eqref{eq:project} since \(P_j(X')=P_j\). In the \(f,i\) variables the derivative matrix of \((\xi,\eta)\) is \(S^{-1}\operatorname{diag}(1,0)S\), of trace one. The two entries \(d,g\) supply the remaining two units. The complementary trace is \(6-3=3\).

In either case the fields commute by \eqref{eq:project} and commutation of the free coordinate derivatives. Also \(P_1u=u,\ P_2v=v,\ P_1v=P_2u=0\). Thus \(U=P_1/u,\ W'=P_2/v\) commute and are dual to \(u,v\). In particular these parameters are independent over the field of common constants, as differentiating a relation of minimal degree shows. With \(a'=\alpha u,\ b'=\beta v\), the field \(V=a'U+b'W'\) kills both velocities by \(Vw=0\). Equations \eqref{eq:trace}--\eqref{eq:project} give
\[
 P_1\alpha+P_2\beta+2(\alpha+\beta)=0,\qquad
 U(uv a')+W'(uv b')=0,
\]
where the second expression is \(uv\) times the first. Lemma~\ref{lem:plane} contradicts \(\alpha\ne\beta\). This excludes the split case, including when one velocity vanishes.

\subsection*{A coordinate check of the density}
Here are explicit coordinates illustrating both reductions. Label the rows and columns with the distinguished term at permutation \(132\), so \(A=B=C=D=E=1,F=q\). For the column calculation we illustrate the case where the first two columns have constant ratios. The projector argument above already treats every position of the distinguished term. In each formula the parameters are ordered \(u,v,r,t,\ell,n\), with \(b,c\) additional free coordinates and \(a\) solved from \(G=0\). In rank one use
\(X'=(u,ru,tu,v,\ell v,nv)\). The last four parameters are recovered as the respective ratios. The Jacobian is \(u^2v^2\) and \(Q_1=uv(rn+qt\ell)\).

In rank two with the first two columns constant put
\(r=g/d,\ t=h/e,\ \ell=Q_1/(de),\ n=Q_2/(de)\).
Writing \(H=qt-r\), the inverse is
\[
 X'=\left(u,v,\frac{\ell u-nv}{H},ru,tv,
                 \frac{-r\ell u+qtnv}{H}\right).
\]
Indeed \(Q=uv(\ell,n,t+r)^t\). The \(g,h\) block contributes \(uv\) and the \(f,i\) block in \(\ell,n\) contributes \(uv/H\) in the indicated order. Thus the Jacobian is \(u^2v^2/H\). In both cases the four ratios are first integrals by the constant row or column ratios and \eqref{eq:jets}. Dividing the Jacobian by \(Q_1\) leaves \(uv\) times a nonzero first integral. Ordinary divergence for a flat two-dimensional density would discard an essential factor.

\section{A volume identity in the transverse case}\label{sec:flux}

Return to the full frame \(B=[b_1,b_2,b_3]\) in nine coordinates, numbering the pivot columns for convenience. For \(v\in K^9\) let
\(\mathcal R(v)=[v,R_1v,\ldots,R_4v]\), where the \(R_j\) are diagonal projections onto the first two rows and first two columns. The notation \(R_jv\) here is matrix multiplication. Its value at \(x\) defines the corresponding Euler field. Put \(g(v)=\nabla G_q(v)\).

\begin{proposition}\label{prop:flux}
In the transverse case the matrix \([B,\mathcal R(x)]\) has rank eight. There is \(\kappa\in K^\times\), killed by all three frame fields, such that for \(v=zx+By\) and every \(\nu\)
\begin{equation}\label{eq:cof}
 \det[\ee_\nu,B,\mathcal R(v)]=\kappa z^3 g_\nu(v)
 \quad\text{in }K[z,y_1,y_2,y_3].
\end{equation}
Also \(G_q(v)=0\) identically. The map \((z,y)\mapsto v\) is injective.
\end{proposition}
\begin{proof}
Transversality and the independence of the five weights give the rank assertion, because all \(x_i\) are nonzero. In particular \(x\) is independent of \(B\). All eight columns are tangent at \(x\). Put the eliminated coordinate \(o\) first. It need not be a frame pivot. Projection off \(o\) identifies the tangent space with \(K^8\), since \(g_o(x)\ne0\). If \(J\) is the resulting eight by eight determinant then \(J\ne0\). Both linear functionals given by a first column in the determinant and by the gradient vanish on the same hyperplane. Their ratio is \(\kappa=J/g_o(x)\).

To prove constancy of this ratio, let \(e\) be any of the five weights, and let \(p_j\) be the pivot of \(b_j\). Replace its Euler field by
\[
 T_e=R_e-\sum_j e_{p_j}x_{p_j}V_j .
\]
This operation preserves \(J\). From \eqref{eq:weight},
\([V_j,R_e]x_i=e_{p_j}B_{ij}\).
The correction cancels this bracket, since the \(V_j\) commute and \(V_jx_{p_l}=\delta_{jl}\). Thus all eight corrected fields commute with every \(V_j\). Evaluating \(\mathcal L_{V_j}\Omega=0\) on them gives \(V_j(\rho J)=0\). Only constancy in these three directions is asserted.

For a polynomial \(H\) whose coefficients are killed by all \(V_j\), the coefficient of \(Y^\gamma\) in \(H(x+BY)\) is \(V^\gamma H(x)/\gamma!\). This follows by the product rule, as the \(V_j\) commute and kill \(B\), and \(Y\) is a tuple of formal constants. Apply this to \(G_q\) and to the nine differences of the two sides of \eqref{eq:cof} at \(z=1\) viewed as polynomials in the point. Their values at \(x\) vanish. Homogeneity of degrees five and two now gives \eqref{eq:cof}, including at \(z=0\).

In particular the column \(v\) inside \(\mathcal R(v)\) can be replaced by \(zx\) in the determinant. Cancelling the polynomial factor \(z\) leaves the power \(z^2\) on the right. In that version the five remaining columns, including \(\ee_\nu\), are taken modulo \(L=\Span(x,b_1,b_2,b_3)\). Adding any vector of \(L\) to one of them has no effect. This gives the quotient volume directly, without an identification of the quotient with a chosen coordinate space.
\end{proof}

We now work over an algebraic closure of \(K\). Every identity just obtained holds there as a polynomial identity. We need no extension of derivations in this step.

\begin{lemma}\label{lem:alive}
At every point \(v=x+By\), each stripe has a nonzero cell, \(g(v)\ne0\), and \([B,\mathcal R(v)]\) has rank eight.
\end{lemma}
\begin{proof}
If a stripe vanishes, its indicator supplies a relation among the five torus columns. Thus \eqref{eq:cof} gives \(g(v)=0\). By permuting stripes or transposing, suppose the first row is empty. Use the six nonzero weights and notation \(A,\ldots,F,\Delta\) from Section~\ref{sec:split}. The last two rows satisfy \(Q=0\). If the second row is full, the matrix defining \(Q\) forces the third row to be empty. If a cell in the second row is zero, say \(d=0\), then \(fg=eg=0\). Either the second row is empty or the first column is empty. Thus a second stripe vanishes.

The two independent indicators now give rank at most six for the eight directions. Every determinant on the left of \eqref{eq:cof} has zero first variation along \(v+\epsilon x\), by multilinearity. On the right \(z=1+\epsilon\), so \(g(v)=0\) implies
\[
 (\operatorname{Hess}G_q)(v)x=0 .
\]
In the components indexed by the second row this says that the third row of \(v\) is coupled to the first row of \(x\) by the trilinear form \(G_q\), with zero result. The matrix of this pairing, for first row \((a_0,b_0,c_0)\), is
\[
 \begin{pmatrix}0&Cc_0&Eb_0\\Dc_0&0&Aa_0\\Bb_0&Fa_0&0\end{pmatrix}
\]
of determinant \(\Delta a_0 b_0 c_0\ne0\). The third-row equations use its transpose. Hence \(v=0\), contrary to injectivity.

If every cell is nonzero, the same invertible pairing shows \(g(v)\ne0\). For incomplete support with each stripe occupied we show more. At least three partial derivatives have exactly one surviving product. Put a zero in \(a\). Each occupied pair from \(\{b,c\}\times\{d,g\}\) forces a distinct derivative among \(e,f,h,i\). If \(b,c,d,g\) are all occupied, this suffices. Otherwise by transposition and permutation take \(b\ne0,\ c=0\). When \(dg\ne0\), the derivatives at \(f,i\) are forced, and one at \(d,g\) is forced since \(f\) or \(i\) is occupied. In the remaining case take \(d\ne0,g=0\). The derivative at \(i\) is forced. If \(i\ne0\), so are those at \(d,b\). If \(i=0\), then \(fh\ne0\) and those at \(a,g\) are forced. These tests use only the nonzero weights. In all cases \eqref{eq:cof} yields rank eight.
\end{proof}

\section{Nine forms on the transverse space}\label{sec:grid}

Divide each cell of \(zx+By\) by the corresponding \(x_i\). From now on \(a,\ldots,i\) denote the resulting linear parts in \(y\) on a three-dimensional space \(Y\). Put \(a_z=z+a(y)\), and so on. A \emph{constant cell} means that its linear part is zero. We write \(\bar a=1+a(y)\) on the affine slice, and likewise for other cells. With the three factors of the marker absorbed into each coefficient the identity becomes
\begin{equation}\label{eq:grid}
 Aa_z e_z i_z+Bb_z f_z g_z+Cc_z d_z h_z+
 Dc_z e_z g_z+Eb_z d_z i_z+Fa_z f_z h_z=0.
\end{equation}
All six coefficients are nonzero and
\(\Delta=ABC+DEF=(1+q)\prod x_i\ne0\).
The following rules will be used after any row or column permutation or transposition. The coefficients follow the monomials under these operations.

\begin{enumerate}
\item No stripe vanishes on the affine slice. Equivalently the three homogeneous forms of every stripe span the form \(z\), since their common kernel is contained in \(z=0\).
\item The three directional columns of the linear parts and the five torus columns on the slice are independent at every point. In particular the nine linear parts span \(Y^*\) and no nonzero direction is a row and column dilation at any point.
\item Equal linear parts in two distinct cells must both be zero.
\end{enumerate}
The first two rules follow from Lemma~\ref{lem:alive}, since scaling rows of the eight-column matrix by the inverse marker entries preserves rank. For the third, a repeated nonzero linear part gives a common affine zero of the two cells. At this point their rows in the eight-column matrix coincide after normalization. All maximal minors deleting other rows vanish. Equation~\eqref{eq:cof} would give a gradient supported on at most two positions, contrary to the incomplete-support calculation in Lemma~\ref{lem:alive}.

\begin{lemma}\label{lem:adj}
There are no two constant cells in a stripe.
\end{lemma}
\begin{proof}
Suppose \(a=b=0\). First \(c\ne0\). Otherwise cancel \(z\) from \eqref{eq:grid}. The last two rows of homogeneous forms would have totally isotropic image for the quadratic form
\[
 Aei+Bfg+Cdh+Deg+Edi+Ffh
\]
on six variables. The pairing between the two triples has determinant \(\Delta\), so a totally isotropic space has dimension at most three, by inclusion in its orthogonal complement. Yet the map from \((z,y)\) to the two triples is injective. A kernel element gives a direction with value \(-z\) in the last two rows and zero elsewhere, a torus dilation at the marker, excluded by rule 2 except for the zero element. This excludes any constant stripe.

Next a constant rectangle \(a=b=d=e=0\) is impossible. The map
\[
 y\longmapsto(c-f,g-h,i-h-f)(y)
\]
is injective by rule 2 at the origin, since a kernel vector gives the sum of a third-column and a third-row dilation. Hence it is onto. Using \(A+B+C+D+E+F=0\) at the marker, the linear term of \eqref{eq:grid} at \(z=1\) is
\[
 (C+D)(c-f)+(B+D)(g-h)+(A+E)(i-h-f)=0.
\]
Thus \(C+D=B+D=A+E=0\) and also \(B+F=0\) by the marker equation. This implies \(\Delta=0\).
If \(d=0\), setting \(z=0\) gives \(Dceg=0\). Since \(c,g\ne0\) by the constant-stripe exclusion, \(e=0\), the forbidden rectangle. By symmetry \(d,e,g,h\) are all nonzero.

The cubic part now gives \(Cdh+Deg=0\). Factorization of linear forms gives one of
\[
 (e,h)=(L d,M g),\qquad (g,h)=(L d,M e),
 \qquad CM+DL=0.
\]
Here \(L,M\) are nonzero and different from one by rule 3. The four forms cannot all be proportional. Indeed choose \(d(y)=-1\). Then \(\bar e\ne0\). The two independent directions of their common kernel are supported in column three, as is the corresponding column dilation. By rule 2 these are three independent vectors. But the equation on that column is linear, with coefficients
\[
 (C\bar d\bar h+D\bar e\bar g,\quad B\bar g+F\bar h,\quad A\bar e+E\bar d)
\]
on \((\bar c,\bar f,\bar i)\). The last coefficient is nonzero, and the linear equation annihilates both kernel directions and the column dilation. This is impossible.

In the first factorization \(d,g\) are therefore independent. Choose a nonzero vector in their common kernel and denote variations by primes. Differentiate the slice identity along it. Evaluating at \(d=g=-1\), and then at \(e=h=-1\), gives
\[
 A(1-L)i'+F(1-M)f'=0,\qquad
 E(1-L^{-1})i'+B(1-M^{-1})f'=0 .
\]
The determinant equals \((1-L)(1-M)(FE/L-AB/M)\ne0\), using \(CM+DL=0\) and \(\Delta\ne0\). Thus \(i'=f'=0\). The coefficient of \(\bar c\) cannot vanish identically, since its constant and linear coefficients would give \(C+D=C+DL=0\), forcing \(L=1\). Hence \(c'=0\), violating injectivity.

In the second factorization \(d,e\) are independent. At \(d=e=-1\) the second row requires \(\bar f\ne0\), and at \(g=h=-1\) the third row requires \(\bar i\ne0\). The incidence equation at these two points gives
\[
 B(1-L)+F(1-M)=0,\qquad
 AL(1-M)+EM(1-L)=0.
\]
Multiplying the first by \(CAL\) and subtracting \(CF\) times the second gives \(\Delta L(1-L)=0\), the last contradiction.
\end{proof}

\begin{lemma}\label{lem:free}
In a stripe without constant cells the three linear parts span a line.
\end{lemma}
\begin{proof}
Otherwise take \(a,b\) independent and \(c\ne0\) on the first row. By rule 1 the map \((z,y)\mapsto(a_z,b_z,c_z)\) has rank three. Indeed its image contains the two independent directions from \(a,b\), while the vector \((1,1,1)\) cannot lie in the image at \(z=0\). Thus the three linear parts have rank two. Let \(Y_0\ne0\) generate their common kernel.

On the affine line \(\bar a=\bar b=0\), with direction \(Y_0\), one has \(\bar c\ne0\) and
\[
 C\bar d\bar h+D\bar e\bar g=0.
\]
Here \(\bar d=0\) if and only if \(\bar e=0\), since otherwise one column is empty. Likewise for \(\bar g,\bar h\). Two affine functions on a line with the same zero set either both have zero slope or both have nonzero slope, including when one vanishes identically. At least one of \(a,c\) and \(b,c\) is independent. The same argument on the corresponding second line shows that each of the remaining rows has either all slopes nonzero or all slopes zero.

Write primes for evaluation on \(Y_0\). The coefficient of \(t^2\) after replacing \(y\) by \(y+tY_0\) in \eqref{eq:grid}, and surjectivity of the first homogeneous triple, give
\[
 Ae'i'+Ff'h'=Bf'g'+Ed'i'=Cd'h'+De'g'=0 .
\]
Multiplying the three equalities with their second terms moved to the right gives \(\Delta d'e'f'g'h'i'=0\). Thus at most one row moves, and injectivity requires one. Take it to be the second.

Now \(g\in\Span(a)\), \(h\in\Span(b)\), \(i\in\Span(c)\). For if \(a,g\) were independent, one could kill both cells on the slice, then kill the remaining one in their column by moving along \(Y_0\). The other columns work identically.

If the third row has rank at least two in its linear parts, the first and third homogeneous triples define surjections \(L_1,L_3:k'^4\to k'^3\), where \(k'=\overline K\). Both have kernel spanned by \((0,Y_0)\). The linear coefficient along \(Y_0\) is
\[
 (L_1 v)^t
 \begin{pmatrix}0&Ff'&Ae'\\Bf'&0&Ed'\\De'&Cd'&0\end{pmatrix}
 L_3 v=0 \qquad (v\in k'^4).
\]
The middle matrix is invertible, of determinant \(\Delta d'e'f'\). On the common quotient of dimension three this gives a nondegenerate alternating bilinear form, impossible in odd dimension.

Hence the third row has linear rank at most one. Since \(a,b\) are independent, at least one of \(g,h\) is zero. Interchange columns if necessary so that \(g=0\). By Lemma~\ref{lem:adj}, \(h,i\ne0\), hence \(b,c\) are proportional. Choose a direction with \(a\)-value one and \(b\)-value zero. It fixes the third row and the last two cells of the first. The mixed coefficient with \(Y_0\) in \eqref{eq:grid} is \(Ae'i_z+Ff'h_z=0\) identically. Comparing the coefficient of \(z\) and then the linear forms gives \(i=h\), contradicting rule 3.
\end{proof}

\begin{proof}[End of the transverse case]
By Lemma~\ref{lem:adj}, constants occupy a partial matching. If there is at most one, reserve its position, say \(a\), choosing any position if none is constant. The two remaining rows and two remaining columns are free of constants. Lemma~\ref{lem:free} and their nonzero intersections put all eight other forms on the same line. Even with \(a\) this gives rank at most two.

If there are two constants, take them at \(a,e\). The last row and last column share the nonzero \(i\), so all their forms are nonzero multiples of \(i\). Hence \(b,d,i\) are coordinates on \(Y\) by injectivity. At \(z=0\) and \((b,d,i)=(1,0,1)\) only \(Bbfg\) survives, a contradiction.

Finally take three constants on the diagonal \(a,e,i\). The equation at \(z=0\) equates the products of \((g,b,f)\) and \((c,d,h)\) up to a nonzero scalar. Unique factorization matches their entries up to permutation and nonzero factors. Since all six together span \(Y^*\), either triple is a basis. In the affine coordinates \(u=(1+g,1+b,1+f)\) write
\[
 (1+c,1+d,1+h)_j=t_j u_{\sigma(j)}+s_j,\qquad t_j\ne0.
\]
Equation \eqref{eq:grid} on the slice becomes
\[
 A+B u_1u_2u_3+C\prod_{j=1}^3(t_j u_{\sigma(j)}+s_j)
 +\sum_{j=1}^3 p_j u_j(t_j u_{\sigma(j)}+s_j)=0,
 \qquad (p_1,p_2,p_3)=(D,E,F).
\]
A fixed point of \(\sigma\) produces an uncancelled square. Reindexing simultaneously, we may take \(\sigma=(123)\). Comparison of the constant, cubic and three mixed quadratic coefficients gives
\[
 A=-Cs_1s_2s_3,\quad B=-Ct_1t_2t_3,\quad
 (p_1,p_2,p_3)=-C(t_3s_2,t_1s_3,t_2s_1).
\]
Thus \(ABC=-DEF\), again impossible. This exhausts the alternatives, excludes size six for \(q\ne0,-1\), and together with Proposition~\ref{prop:grid} proves Theorem~\ref{th:family}. Taking \(q=1\) proves Corollary~\ref{th:main}.
\end{proof}

\section{Scope and verification}\label{sec:scope}

The argument uses irreducibility on the affine hypersurface and retains the residue density through both specializations. The independent homogenizing variable is useful for comparison with orbit closures. We never apply the irreducible hypersurface argument to the reducible form \(t^3 G_q\). One can retain the extra coordinate on the chart \(t\ne0\) of the simple component \(G_q(X)=0\). In the original coordinates the density is \(t^{-3}/(G_q)_o(X)\). Under \(X=tx\), the partial derivative in the denominator acquires a further \(t^2\) and the eight free physical differentials contribute \(t^8\) alongside \(dt\). Thus the form pulls back to \(\pm t^3dt\wedge\Omega\). The affine argument uses the three directions at fixed \(t\).

These two families give no separation of the complexity classes VP and VNP.

The Lean 4 verification starts in \texttt{Unified25.lean}. In the namespace \texttt{IntegralChart}, the declarations \texttt{Products20.disjoint\_products} and \texttt{AllSupports.classification} give the two theorems over algebraically closed fields of characteristic zero. The declaration \texttt{Products20.complex\_equality} specializes the first to \(\CC\), and \texttt{Chow25.maximum} gives Corollary~\ref{cor:chow}. The polynomial called \(H_{\alpha,\beta}\) here is \texttt{AllSupports.W} in the incidence grid. The declaration \texttt{Split24.finite\_spec} uses only standard mathematical objects for the permanent, with the finite coefficient exclusion and a size-seven witness over \(\CC\). The ancillary files contain the Lean project, finite-coordinate checks and scripts for the symbolic calculations. Some intermediate arguments differ. In particular the exposition selects curves in the compactified graph, while the formal development uses a valuation construction. Formal checking applies to the propositions in the code. It does not certify the wording of this article.

\paragraph{Relationship to earlier work.}
The exact matching classification and the upper bound overlap with \cite[Proposition 5.2]{Matching}, which studies the Jacobian scheme. Version~1 of this article \cite{Earlier} proposed a candidate proof of the same border equality for the permanent. Its Lemmas~2.1--2.2 already use kernel translations, changes of frame and limiting residues, and its subsequent argument uses diagonal weights. Here we develop these ideas into a support criterion, answer Xu's question on disjoint products and give a new proof for the permanent within the classification of all weighted matching cubics. We do not rely on the earlier classification of centres or the lifting argument for a divisor. The formalization of this revision does not certify the argument in version~1.

\paragraph{Research methods and AI assistance.}
Sasha Lempers proposed the research idea and coordinated the project. OpenAI's ChatGPT and Codex generated the proof arguments, explored and revised proof strategies, wrote and ran symbolic calculations, developed and debugged the Lean formalizations, checked references, and drafted and revised the exposition. The available records identify GPT-6.3 Astra Ultra for some stages of this work. Separate internal AI-assisted checks included a rebuild of all 176 Lean modules using OpenAI Codex (GPT-6). The Lean kernel checks formal proofs against their stated types. Neither the kernel checks nor the internal critical readings constitute external peer review.

\end{document}